\documentclass{amsart}

\usepackage{geometry}
\usepackage{amsmath}
\usepackage{amssymb}
\usepackage{mathrsfs}
\usepackage{MnSymbol}
\usepackage{graphicx}
\usepackage{float}
\usepackage{amsthm}
\usepackage{tikz-cd}
\usepackage{cancel}
\usepackage{dynkin-diagrams}
\usepackage{hyperref}
\usepackage{tikz}
\usepackage[utf8]{inputenc}

\title{Genus bounds for curves in complete intersections}

\author{Haesong Seo}
\address{The Research Institute of Basic Sciences, Seoul National University, 1, Gwanak-ro, Gwanak-gu, Seoul 08826, Republic of Korea}
\email{hss1721@snu.ac.kr}
\date{\today}


\def\Symm{\operatorname{Sym}}

\def\pr{\operatorname{pr}}

\newtheorem{theorem}{Theorem}[section]

\newtheorem{lemma}[theorem]{Lemma}
\newtheorem{proposition}[theorem]{Proposition}

\theoremstyle{definition}

\newtheorem{assumption}{Assumption}

\newtheorem{remark}[theorem]{Remark}

\def\BigRoman{\uppercase\expandafter{\romannumeral\number\count 255}}
\def\Romannumeral{\afterassignment\BigRoman\count255=}
\DeclareMathAlphabet{\mathpzc}{OT1}{pzc}{m}{it}

\def \CC {\mathbb{C}}

\def \FF {\mathbb{F}}
\def \GG {\mathbb{G}}
\def \HH {\mathbb{H}}

\def \PP {\mathbb{P}}
\def \QQ {\mathbb{Q}}

\def \ZZ {\mathbb{Z}}

\def \Ccal {\mathcal{C}}

\def \Ical {\mathcal{I}}

\def \Lcal {\mathcal{L}}
\def \Mcal {\mathcal{M}}

\def \Ocal {\mathcal{O}}

\def \Ucal {\mathcal{U}}

\def \Xcal {\mathcal{X}}
\def \Ycal {\mathcal{Y}}

\def \hbar {\bar{h}}

\begin{document}
    
\begin{abstract}
    We prove that a very general complete intersection of dimension $m \ge 2$, codimension $c$, and multidegree $(d_1, \dots, d_c)$ in the projective space is Demailly/Lang hyperbolic if and only if the sum $d \coloneqq d_1+\dots+d_c$ is at least $2m+c$ for $m = 2$ and at least $2m+c-1$ for $m \ge 3$.
    This gives a complete classification of algebraic hyperbolicity of very general complete intersections.
\end{abstract}

\maketitle

\section{Introduction}

A compact complex manifold $X$ is \emph{hyperbolic} if every holomorphic map $f:\CC \to X$ is constant.
The conjecture of Lang~\cite{Lang1986} states that a complex projective manifold $X$ is hyperbolic if and only if it is \emph{Lang hyperbolic}, i.e., every subvariety of $X$ is of general type.
Later, Demailly~\cite{Demailly1997} showed that a complex hyperbolic projective manifold $X$ is \emph{Demailly hyperbolic}, i.e., there are an ample divisor $A$ on $X$ and a real number $\varepsilon > 0$ such that
\begin{equation} \label{eqn: Demailly hyperbolicity}
    2g(C^{\nu})-2 \ge \varepsilon \deg_C A
\end{equation}
for any integral curve $C \subset X$, where $C^{\nu}$ is the normalization of $C$.
In a recent preprint by Qin--Tian \cite{QT2026}, they proved the implication of Lang hyperbolicity from Brody hyperbolicity for compact complex manifolds, thereby proving one direction of Lang's conjecture.

All these hyperbolicity notions are expected to be equivalent, and very general hypersurfaces (more generally, complete intersections) in $\PP^n$ are of particular interest from this point of view.
In 1970, Kobayashi~\cite{Kobayashi1970} conjectured that a general hypersurface of sufficiently large degree in $\PP^n$ is hyperbolic.
This conjecture was first proven by Siu~\cite{Siu2015} and Brotbek~\cite{Brotbek2017}.
Recently, Guo--Hou--Xie~\cite{GHX2026} announced that almost every hypersurface (with respect to the Fubini--Study volume) of degree $d \ge 2n-2$ in $\PP^n$ for sufficiently large $n$ is Brody hyperbolic, while the result for a general hypersurface remains open.
There have also been several work on sharp degree thresholds for hypersurfaces or complete intersections to be (algebraically) hyperbolic, and we summarize relevant works:
\begin{itemize}
    \item Clemens~\cite{Clemens1986}, Ein~\cite{Ein1988,Ein1991}, Voisin~\cite{Voisin1996,Voisin1998}, Pacienza~\cite{Pacienza2003, Pacienza2004}, Clemens--Ran~\cite{CR2004}: hypersurfaces of degree $d \ge 2n-1$ for $n \ge 3$ or $d \ge 2n-2$ for $n \ge 6$ are Lang hyperbolic.
    \item Coskun--Riedl~\cite{CR2019,CR2023}, Yeong~\cite{Yeong2022}, Lou--Zhao~\cite{LZ2026}: hypersurfaces of degree $d \ge 2n-1$ for $n \ge 3$ or $d \ge 2n-2$ for $n \ge 4$ are Demailly hyperbolic.
    \item Day--Raha~\cite{DR2025}, Bastianelli--Pacienza~\cite{BP2026}: Complete intersections of dimension $m \ge 2$, codimension $c \ge 1$, and multidegree $(d_1, \dots, d_c)$ is Demailly/Lang hyperbolic, provided that the sum $d \coloneqq d_1 + \dots + d_c \ge 2m+c$ for $m \ge 2$ or $d \ge 2m+c-1$ for $m \ge \max \{ c+2, 5 \}$.
\end{itemize}

In this paper, we provide the complete classification of Demailly/Lang hyperbolicity of very general complete intersections, covering the remaining cases in \cite{BP2026}.

\begin{theorem} \label{thm: main theorem}
    Let $X \subset \PP^n$ be a very general complete intersection of dimension $m \ge 2$, codimension $c \ge 1$, and multidegree $(d_1, \dots, d_c)$.
    Then the following are equivalent:
    \begin{enumerate}
        \item \label{thm: main 1} $d = d_1+\dots+d_c \ge 2m+c-1$ if $m \ge 3$ and $d \ge 2m+c$ if $m=2$;
        \item \label{thm: main 2} $X$ is Lang hyperbolic; and
        \item \label{thm: main 3} $X$ is Demailly hyperbolic.
    \end{enumerate}
\end{theorem}

\begin{remark} \label{rmk: containment of line}
    \begin{enumerate}
        \item In the degree range (\ref{thm: main 1}), $X$ does not contain a line by the incidence argument.
        \item On the other hand, if $m \ge 3$ and $d < 2m+c-1$, then $X$ contains a line by \cite[Th\'eor\`eme~2.1]{DM1998}; if $m = 2$ and $d < 2m+c$, then $X$ is either a del Pezzo surface or a K3 surface, so it contains a rational curve (cf. \cite{CGL2022}).
        In particular, (\ref{thm: main 2}) or (\ref{thm: main 3}) implies (\ref{thm: main 1}) in Theorem~\ref{thm: main theorem}.
    \end{enumerate}
\end{remark}

The paper is organized as follows.
In Section~\ref{sec: setup}, we introduce the setup of Bastianelli--Pacienza \cite{BP2026}.
In Section~\ref{sec: hyperbolicity i} and Section~\ref{sec: hyperbolicity ii}, we gather several techniques developed by Voisin~\cite{Voisin1998}, Javanpeykar--Kamenova~\cite{JK2020}, Coskun--Riedl~\cite{CR2023}, and Lou--Zhao~\cite{LZ2026} to prove Theorem~\ref{thm: main theorem} in Section~\ref{sec: proof of main theorem}.

\subsection*{Acknowledgments}

The author is supported by the National Research Foundation of Korea (NRF) grant funded by the Korean government (MSIT) (RS-2025-00564460).

\subsection*{AI disclosure}

The author used gpt-6.1-sol and gpt-6.2-sol to assess the feasibility of several directions he proposed, check intermediate arguments for gaps, and assist with revisions to the manuscript.
The author takes full responsibility for the contents of the present article.

\section{Setup} \label{sec: setup}

We follow the framework of Bastianelli--Pacienza~\cite{BP2026}.
We are given integers $n \ge c \ge 1$ and a tuple $\mathbf{d} \coloneqq (d_1,\dots,d_c)$ of integers with $2 \le d_1 \le \dots \le d_c$.
Write
\begin{equation} \label{eqn: paramterizing space}
    S^{d} \coloneqq H^0(\PP^n,\, \Ocal_{\PP^n}(d)),\qquad
    S^{\mathbf{d}} \coloneqq \bigoplus_{i=1}^c S^{d_i}.
\end{equation}
For later use, we also write
\begin{equation} \label{eqn: paramterizing space vanishing}
    S_Z^{d} \coloneqq H^0(\PP^n,\, \Ocal_{\PP^n}(d) \otimes \Ical_Z),\qquad
    S_Z^{\mathbf{d}} \coloneqq \bigoplus_{i=1}^c S_Z^{d_i}
\end{equation}
for a closed subvariety $Z \subset \PP^n$, and define the \emph{kernel bundle} by
\begin{equation} \label{eqn: kernel bundle}
    M_d \coloneqq \ker\left[ S^d \otimes \Ocal_{\PP^n} \xrightarrow{\mathrm{ev}} \Ocal_{\PP^n}(d) \right]
\end{equation}
and
\begin{equation} \label{eqn: kernel bundle sum}
    M_{\mathbf{d}} \coloneqq \bigoplus_{i=1}^c M_{d_i}.
\end{equation}

Assume that we are given a very general complete intersection $X \subset \PP^n$ of multidegree $(d_1,\cdots,d_c)$ and a generically injective map $f:Y \to X$ from a smooth complete curve $Y$.
Then there exists a $(\mathrm{GL}_{n+1}(\CC) \times \CC^{\times})$-equivariant \'etale morphism $\Ucal \to S^{\mathbf{d}}$ such that for the universal family $\Xcal \subset \PP^n \times \Ucal$ of complete intersections, there is a $(\mathrm{GL}_{n+1}(\CC) \times \CC^{\times})$-equivariant versal family $\Ycal \to \Ucal$ of smooth complete curves together with a $(\mathrm{GL}_{n+1}(\CC) \times \CC^{\times})$-equivariant generically injective map $i:\Ycal \to \Xcal$ over $\Ucal$.
Since $X$ is very general, note that for general $t \in \Ucal$, $i_t:\Ycal_t \to \Xcal_t$ is generically injective and it has the same degree and genus as $f:Y \to X$.
Define the \emph{vertical tangent sheaves} as distributions
\begin{equation} \label{eqn: vertical tangent sheaf}
    T_{\Xcal/\PP^n} \coloneqq \ker\left[ T_{\Xcal} \xrightarrow{d\pi} \pi^{\ast}T_{\PP^n} \right], \qquad
    T_{\Ycal/\PP^n} \coloneqq \ker\left[ T_{\Ycal} \xrightarrow{d(\pi \circ i)} i^{\ast}\pi^{\ast}T_{\PP^n} \right]
\end{equation}
for the projection map $\pi:\Xcal \to \PP^n$.
By the $(\mathrm{GL}_{n+1}(\CC) \times \CC^{\times})$-invariance, $\Ycal$ dominates $\PP^n$, so there is a commutative diagram
\begin{equation} \label{eqn: normal sheaf is dominated}
\begin{tikzcd}
    & 0 \arrow[d] & 0 \arrow[d] & & \\
    0 \arrow[r] & T_{\Ycal/\PP^n} \arrow[r] \arrow[d] & i^{\ast}T_{\Xcal/\PP^n} \arrow[r] \arrow[d] & N_{\Ycal/\Xcal} \arrow[r] \arrow[d, equal] & 0 \\
    0 \arrow[r] & T_{\Ycal} \arrow[r, "di"] \arrow[d, "d(i \circ \pi)"'] & i^{\ast}T_{\Xcal} \arrow[r] \arrow[d, "i^{\ast}(d\pi)"'] & N_{\Ycal/\Xcal} \arrow[r] & 0 \\
    & i^{\ast}\pi^{\ast}T_{\PP^n} \arrow[r, equal] \arrow[d] & i^{\ast}\pi^{\ast}T_{\PP^n} \arrow[d] & & \\
    & 0 & 0 & &
\end{tikzcd}
\end{equation}
where $N_{\Ycal/\Xcal}$ is the normal sheaf.
Then we have the following:

\begin{theorem}[cf. {\cite[Proposition~2.1]{CR2023}}] \label{thm: versal family framework}
    \begin{enumerate}
        \item $T_{\Xcal/\PP^n} \simeq \pi^{\ast}M_{\mathbf{d}}$.
        \item $N_{\Ycal/\Xcal}|_{\Ycal_t} \simeq N_{\Ycal_t/\Xcal_t}$ for general $t \in \Ucal$.
    \end{enumerate}
\end{theorem}

\begin{remark} \label{rmk: global generation}
    The natural map $S^{d-1} \times M_1 \to M_d$ is surjective by the projective normality.
    Thus the vector bundle
    \[
        M_1(1) \simeq \bigwedge^{n-1} M_1^{\vee} 
    \]
    is globally generated.
    In particular, $M_d(1)$ is globally generated as well (see also \cite[Proposition~2.2(i)]{Pacienza2003}).
\end{remark}

\section{Hyperbolicity results I: Line scroll} \label{sec: hyperbolicity i}

For the rest of the paper, we use the notations in Section~\ref{sec: setup} and assume the following.

\begin{assumption} \label{assump: ci}
    \begin{enumerate}
        \item $X \subset \PP^n$ is a very general complete intersection of dimension $m \ge 3$, codimension $c \ge 1$, and multidegree $(d_1,\dots,d_c)$.
        Say $X$ is defined by $\mathbf{F} \coloneqq (F_1, \dots, F_c) \in S^{\mathbf{d}}$; and
        \item $d \coloneqq d_1+\dots+d_c = 2m+c-1$.
    \end{enumerate}
\end{assumption}

\noindent We will also simply put $f: Y \to X$ for $i_t:\Ycal_t \to \Xcal_t$ for general $t \in \Ucal$.

\subsection{Miscellaneous} \label{subsec: misc}

Recall from \cite{Ein1991} that every subvariety of a very general complete intersection exhibits the following twisted genus bound:

\begin{theorem}[{\cite[Theorem~2.6]{Ein1991}}] \label{thm: Ein result}
    Under Assumption~\ref{assump: ci}(1), let $d \coloneqq d_1+\dots+d_c$.
    If $Y \subset X$ is an integral subvariety of dimension $k \ge 1$, then for a desingularization $f:\overline{Y} \to Y$, we have
    \[
        H^0(\overline{Y},\, K_{\overline{Y}} \otimes f^{\ast}\Ocal_X(2m+c+1-k-d)) \ne 0.
    \]
\end{theorem}

In particular, for a very general complete intersection with $m \ge 3$ and $d \ge 2m+c-1$, every subvariety of dimension at least three is of general type.

\begin{proposition} \label{prop: surface in Demailly}
    Let $X$ be a Demailly hyperbolic projective manifold.
    For any (possibly non-normal) integral surface $Y\subset X$, its desingularization is of general type.
\end{proposition}

\begin{proof}
    Let $\overline{Y} \to Y$ be a desingularization.
    Then $\overline{Y}$ does not contain infinitely many rational or elliptic curves, so it is birational to either a simple abelian surface or a surface of general type by \cite[Proposition~2.2(1)]{HMZ2014}.
    In the former case, a rational map $A \dashrightarrow X$ from a simple abelian surface $A$ is extended to a regular map by purity.
    By \cite[Corollary~4.5]{JK2020}, $X$ does not admit a nonconstant map from an abelian variety, so $\overline{Y}$ is of general type.
\end{proof}

In \cite{CR2019}, they introduced the \emph{scroll method} to get a refined degree bound for the normal sheaf $N_{Y/X}$ of a curve $Y$ when $X$ is a surface.
This construction is applicable in a general context.

\begin{lemma} \label{lem: surface scroll}
    Under the notations above, let $f:Y \to X$ be a generically injective morphism from a smooth complete curve $Y$.
    If $f^{\ast}M_1$ admits a line bundle quotient $Q$, then
    \[
        \deg_Y Q \ge \left( \frac{1}{d}-1 \right) \deg Y.
    \]
\end{lemma}

\begin{proof}
    The rank-one sheaf $Q$ fits into the following diagram:
    \begin{equation} \label{eqn: surface scroll}
    \begin{tikzcd}
        & 0 \arrow[d] & 0 \arrow[d] & & \\
        & K \arrow[r, equal] \arrow[d] & K \arrow[d] & & \\
        0 \arrow[r] & f^{\ast}M_1 \arrow[r] \arrow[d] & S^1 \otimes \Ocal_Y \arrow[r] \arrow[d] & f^{\ast}\Ocal_X(1) \arrow[r] \arrow[d, equal] & 0 \\
        0 \arrow[r] & Q \arrow[r] \arrow[d] & \widetilde{Q} \arrow[r] \arrow[d] & f^{\ast}\Ocal_X(1) \arrow[r] & 0 \\
        & 0 & 0 & &
    \end{tikzcd}
    \end{equation}
    where $\widetilde{Q}$ is a rank-two vector bundle on $Y$.
    Let $\Sigma \subset \PP^n$ be the image of the projection map $\widetilde{f}:\PP_Y(\widetilde{Q}) \subset \PP^n \times Y \to \PP^n$, then it is a $\PP^1$-scroll over the curve $f(Y)$ and its degree is
    \[
        \deg \Sigma = d_0^{-1}(\deg Y + \deg_Y Q),
    \]
    where $d_0$ is the degree of the map $\widetilde{f}:\PP_Y(\widetilde{Q}) \to \Sigma$.

    Since $X$ does not contain a line in this range by Remark~\ref{rmk: containment of line}(1), $\Sigma$ is not contained in $X$.
    Thus there is a hypersurface $Z \subset \PP^n$ of degree $d_i$ containing $X$ with $\Sigma \not\subset Z$.
    Since $f(Y) \subset X \cap \Sigma \subset Z \cap \Sigma$, this implies that
    \[
        \deg Y \le d_i\deg \Sigma \le d_i (\deg Y + \deg_Y Q),
    \]
    or equivalently,
    \[
        \deg_Y Q \ge \left( \frac{1}{d_i} - 1 \right) \deg Y
        \ge \left( \frac{1}{d} - 1 \right) \deg Y. \qedhere
    \]
\end{proof}

\subsection{Multiplication map} \label{subsec: multiplication map}

Now assume that $m \ge 3$.
Combining Theorem~\ref{thm: versal family framework} with Equation~\ref{eqn: normal sheaf is dominated}, we get a surjection $f^{\ast}M_{\mathbf{d}} \to N_{Y/X}$.
Consider
\[
    S^{\mathbf{d}-\mathbf{1}} \coloneqq \bigoplus_{i=1}^c S^{d_i-1},
\]
then by Remark~\ref{rmk: global generation}, the natural map
\[
    S^{\mathbf{d}-\mathbf{1}} \otimes M_1 \to M_{\mathbf{d}}
\]
is surjective.
Thus the composition
\[
    S^{\mathbf{d}-\mathbf{1}} \otimes f^{\ast}M_1 \to N_{Y/X}
\]
is also surjective.

Let $\gamma(s)$ be the rank of the map $\mu_s:f^{\ast}M_1^{\oplus s} \to N_{Y/X}$ for general choices of $\mathbf{P}_1,\dots,\mathbf{P}_s \in S^{\mathbf{d}-\mathbf{1}}$.
More precisely, for each $x\in Y$, the map $f^{\ast}M_1^{\oplus s}|_x \to N_{Y/X}|_x$ is realized as the linear map
\[
    (S_x^1)^{\oplus s} \to N_{Y/X}|_x
    = \frac{f^{\ast}T_{\Xcal/\PP^n}|_{(x,\mathbf{F})}}{T_{\Ycal/\PP^n}|_{(x,\mathbf{F})}}
    = \frac{S_x^{\mathbf{d}}}{T_{\Ycal/\PP^n}|_{(x,\mathbf{F})}}
\]
given by
\[
    (L_1,\dots,L_s) \mapsto L_1 \cdot \mathbf{P}_1 + \dots + L_s \cdot \mathbf{P}_s \quad \text{mod } T_{\Ycal/\PP^n}|_{(x,\mathbf{F})}
\]
for $L_1, \dots, L_s \in S_x^1$.
Let
\begin{equation} \label{eqn: def of s}
    s_Y \coloneqq \min\{ s\mid \gamma(s) = m-1 \}, \qquad
    s_Y' \coloneqq \min\{ s\mid \gamma(s+1)-\gamma(s) \le 1 \}.
\end{equation}
Since $\gamma(s)$ and $\gamma(s+1)-\gamma(s)$ are both nonincreasing in $s$, clearly $s_Y' \le s_Y \le m-1$ and
\begin{equation} \label{eqn: s and s prime}
    s_Y + s_Y' \le m-1.
\end{equation}

\begin{lemma}[cf. {\cite[Lemma~4.3]{KS2026}}] \label{lem: non Demailly hyperbolic}
    Using notations above, assume that
    \begin{equation} \label{eqn: degree is larger than genus}
        \deg Y > d \cdot (2g(Y)-2).
    \end{equation}
    Then we have two possibilities:
    \begin{enumerate}
        \item $s_Y = m-1$ and $s_Y' = 0$; or
        \item $m = 3$, $s_Y = s_Y' = 1$.
    \end{enumerate}
\end{lemma}

\begin{proof}
    Besides the two possibilities, we have $m \ge 4$ and $s_Y \le m-2$.
    If $s_Y \le m-3$, then by the adjunction formula,
    \begin{align*}
        2g(Y)-2 &= \deg_Y f^{\ast}K_X + \deg_Y N_{Y/X} \\
        &\ge (d-n-1-s_Y) \deg Y \\
        &\ge (m-2-s_Y) \deg Y \ge \deg Y,
    \end{align*}
    which contradicts (\ref{eqn: degree is larger than genus}).
    If $s_Y = m-2$, since $s_Y' = 1 < s_Y = m-2$, the image $Q$ of the composition
    \[
        f^{\ast}M_1 \to \frac{N_{Y/X}}{\mu_{s_Y-1}(f^{\ast}M_1^{\oplus (s_Y-1)})}
        \rightarrow \frac{N_{Y/X}}{\mu_{s_Y-1}(f^{\ast}M_1^{\oplus (s_Y-1)})} / \mathrm{tors}
    \]
    has rank one.
    By Lemma~\ref{lem: surface scroll}, we have
    \[
        2g(Y)-2 \ge (d-n-1-(s_Y-1))\deg Y + \deg_Y Q \ge \frac{1}{d} \deg Y,
    \]
    which contradicts (\ref{eqn: degree is larger than genus}).
\end{proof}

The following lemma replaces the integrability argument in \cite[Chapter~2]{Voisin1998} and \cite[Lemma~3.3]{Pacienza2003}.

\begin{lemma}[cf. {\cite[Lemma~2.12]{CR2023}}] \label{lem: intgrability and constancy}
    Using notations above, assume that for general $\mathbf{F} \in S^{\mathbf{d}}$, there is a closed subvariety $Z \subset \PP^n$ containing $x$ such that $S_Z^{\mathbf{d}} \subset T_{\Ycal/\PP^n}|_{(x,\mathbf{F})}$.
    Then $i(\Ycal) \cap \pi^{-1}(x)$, where $\pi:\Xcal \to \PP^n$ is the evaluation map, is a union of fibers of the map $\pi^{-1}(x) \to \bigoplus_{i=1}^c H^0(Z,\, \Ocal_{\PP^n}(d_i)|_{Z})$ given by $(x,\mathbf{F}) \mapsto \mathbf{F}|_{Z}$.
\end{lemma}

\begin{lemma}[cf. {\cite[Lemmata~3.11 and~3.14]{Yeong2022}}] \label{lem: canonical line}
    Using notations above, assume that $s_Y = m-1$ and $s_Y' = 0$.
    Then we have the following.
    \begin{enumerate}
        \item For general $x \in Y$, there is a unique line $\ell_{x,\mathbf{F}} \subset \PP^n$ passing through $x$ such that $S_{\ell_{x,\mathbf{F}}}^{\mathbf{d}} \subseteq T_{\Ycal/\PP^n}|_{(x,\mathbf{F})}$.
        Moreover, it is one of the ruling lines in the surface scroll $\Sigma \subset \PP^n$ induced by the generic rank-one image $Q$ of $f^{\ast}M_1 \to N_{Y/X}$ as in the proof of Lemma~\ref{lem: surface scroll}.
        \item For each $i$, either $F_i|_{\ell_{x,\mathbf{F}}} = 0$ or $\ell_{x,\mathbf{F}}$ has contact of order $d_i$ with the hypersurface $Z(F_i)$ at $x$.
    \end{enumerate}
\end{lemma}

\begin{proof}
    The item (1) follows directly from the proof of \cite[Lemma~3.11]{Yeong2022}.
    For the item (2), after a change of coordinates, we may assume that
    \[
        x = \{ X_1 = \dots = X_n = 0 \}, \qquad \ell_{x,\mathbf{F}} = \{ X_2 = \dots = X_n = 0 \}.
    \]
    By (1), the restriction map
    \[
        \beta:T_{\Ycal/\PP^n}|_{(x,\mathbf{F})} \to \bigoplus_{i=1}^c H^0(\ell_{x,\mathbf{F}},\, \Ocal(d_i) \otimes \Ocal(-p))
    \]
    has kernel $S_{\ell_{x,\mathbf{F}}}^{\mathbf{d}}$.
    Since $\Ycal$ is $(\mathrm{GL}_{n+1} \times \CC^{\times})$-invariant, by \cite[Lemma~2.1]{BP2026}, $T_{\Ycal/\PP^n}|_{(x,\mathbf{F})}$ contains the elements
    \[
        S_x^1 \cdot \frac{\partial \mathbf{F}}{\partial X_0}, S_x^1 \cdot \frac{\partial \mathbf{F}}{\partial X_1}, \dots, S_x^1 \cdot \frac{\partial \mathbf{F}}{\partial X_n}, \mathbf{F},
    \]
    where
    \[
        \frac{\partial \mathbf{F}}{\partial X_j} \coloneqq \left( \frac{\partial F_1}{\partial X_j}, \dots, \frac{\partial F_c}{\partial X_j} \right).
    \]
    By Lemma~\ref{lem: intgrability and constancy}, $i(\Ycal) \cap \pi^{-1}(x)$ contains the affine space $(x,\mathbf{F}) + S_{\ell_{x,\mathbf{F}}}^{\mathbf{d}}$, so we may assume that $\mathbf{F}$ is general in $(x,\mathbf{F}) + S_{\ell_{x,\mathbf{F}}}^{\mathbf{d}}$.
    Hence the $n-1$ elements
    \[
        \left. X_1 \frac{\partial \mathbf{F}}{\partial X_2} \right|_{\ell_{x,\mathbf{F}}}, \dots, \left. X_1 \frac{\partial \mathbf{F}}{\partial X_n} \right|_{\ell_{x,\mathbf{F}}}
    \]
    are linearly independent modulo the subspace
    \[
        K \coloneqq \left\langle
            \left. X_1 \frac{\partial \mathbf{F}}{\partial X_0} \right|_{\ell_{x,\mathbf{F}}},
            \left. X_1 \frac{\partial \mathbf{F}}{\partial X_1} \right|_{\ell_{x,\mathbf{F}}},
            \mathbf{F}|_{\ell_{x,\mathbf{F}}}
            \right\rangle.
    \]
    By the projective normality, the restriction map
    \[
        f^{\ast}T_{\Xcal/\PP^n}|_{(x,\mathbf{F})} = S_x^{\mathbf{d}} \to \bigoplus_{i=1}^c H^0(\ell_{x,\mathbf{F}},\, \Ocal(d_i) \otimes \Ocal(-p))
    \]
    is surjective, so it follows that
    \[
        \dim \operatorname{Im}(\beta) = d - \dim \frac{f^{\ast}T_{\Xcal/\PP^n}|_{(x,\mathbf{F})}}{T_{\Ycal/\PP^n}|_{(x,\mathbf{F})}}
        = d - (m-1) = n.
    \]
    Hence $\dim K \le \dim \operatorname{Im}(\beta) - (n-1) = 1$, which proves the item (2).
\end{proof}

\section{Hyperbolicity results II: Plane scroll} \label{sec: hyperbolicity ii}

\subsection{Plane scroll} \label{subsec: plane scroll}

Under Assumption~\ref{assump: ci}, there are only finitely many possible multidegrees for threefolds: the possible multidegrees are $(6)$, $(2,5)$, $(3,4)$, $(2,2,4)$, $(2,3,3)$, $(2,2,2,3)$, and $(2,2,2,2,2)$.
Among them, sextic threefolds are known to be Demailly hyperbolic by Lou--Zhao \cite{LZ2026}, so we may assume that $c \ge 2$.
In the remaining of this section, we assume Lemma~\ref{lem: non Demailly hyperbolic}(2), i.e., there is a dominant map $f^{\ast}M_1 \to N_{Y/X}$.

Let $Q$ be the rank-two image of $f^{\ast}M_1 \to N_{Y/X}$.
Then the diagram (\ref{eqn: surface scroll}) yields a rank-three vector bundle $\widetilde{Q}$ together with a surjection $S^1 \otimes \Ocal_Y \to \widetilde{Q}$, which gives a regular map $\phi:Y \to \GG \coloneqq \GG(2,n)$.
Let $X' \subset \PP^n$ be a complete intersection of multidegree $(d_1, \dots, d_{c-1})$ defined by $\mathbf{F}_1, \dots, \mathbf{F}_{c-1}$, so $X \subset X'$.
Then we have the following dichotomy:
\begin{itemize}
    \item $\phi(x) \not\subset X'$ for general $x \in Y$;
    \item $\phi(x) \subset X'$ for each $x \in Y$.
\end{itemize}
Denote by $\FF \coloneqq F_2(X') \subset \GG$ the Fano scheme of planes in $X'$.

\begin{lemma} \label{lem: Fano scheme of planes}
    Let $X' \subset \PP^n$ be a general complete intersection fourfold of multidegree $\mathbf{d}' \coloneqq (d_1, \dots, d_{c-1})$.
    Then we have the following.
    \begin{enumerate}
        \item if $\mathbf{d}' = (2)$, then $\FF = F_2(\QQ^4)$ is the orthogonal Grassmannian $\mathrm{OG}(3,6)$, which is smooth of dimension three;
        \item if $\mathbf{d}' = (2, 2)$, then $\FF$ is finite;
        \item if $\mathbf{d}' \in \{ (3), (2,3), (2,2,2), (2,2,2,2) \}$, then $\FF = \varnothing$. 
    \end{enumerate}
\end{lemma}

\begin{proof}
    The standard incidence argument works.
\end{proof}

\begin{proposition}[cf. {\cite[Lemma~2.3 and Proposition~2.4]{LZ2026}}] \label{prop: plane section of X}
    Under notations above, any plane curve in $X$ is an integral curve of degree four or five and geometric genus at least three.
    In particular, the only plane curves in $X$ are precisely $X \cap \Lambda$ for $\Lambda \in \FF$.
\end{proposition}

\begin{proof}
    Let $C$ be a plane curve in $X$.
    To prove that $C$ is integral, since $C$ has degree at most five and $X$ has no lines, we need to prove that $X$ has no smooth conics.
    By \cite[Proposition~2.7]{CHT2023}, the family of plane curves of degree $h$ and geometric genus $g$ in planes of $\PP^n$ has dimension at most
    \[
        \dim \GG + 3h+g-1 = 3(n-2) + 3h+g-1.
    \]
    Thus the tuples $\mathbf{F}$ for which $X_{\mathbf{F}}$ contains a plane curve of degree $h$ and geometric genus $g$ form a locus of codimension at least
    \[
        \sum_{i=1}^c [h^0(\PP^2,\, \Ocal_{\PP^2}(d_i)) - h^0(\PP^2,\, \Ocal_{\PP^2}(d_i-h))] - (3(n-2)+3h+g-1).
    \]
    In particular, for $h=2$ and $g=0$, this value is $2 > 0$.
    Hence $X$ does not have smooth conics.
    Similarly, one can exclude the case where $g \le 2$.
    
    If $X \cap \Lambda$ has a curve component for some $\Lambda \in \GG$, then this component has degree at least $4 > d_{c-1}$, so $\Lambda \subset X'$ holds.
    Conversely, for $\Lambda \in \FF$, since $X$ does not have lines, $F_c$ does not vanish along $\Lambda$.
    Thus $X \cap \Lambda$ is a plane curve.
\end{proof}

For sextic threefolds $X$, plane curves in $X$ are exactly of the form $X \cap \Lambda$ for some plane $\Lambda \subset \PP^4$, and they are integral curves of degree six and geometric genus $4 \le g \le 10$ (see \cite[Lemma~2.3 and Proposition~2.4]{LZ2026}).
Combined with Lemma~\ref{lem: Fano scheme of planes}, it follows that $X$ contains plane curves only when $\mathbf{d} \in \{ (6), (2,5), (2,2,4) \}$.

Also, unlike the hypersurface case, there is another option for the map $\phi:Y \to \GG$: the plane $\phi(x)$ for $x \in Y$ is not contained in $X'$.

\begin{proposition} [cf. {\cite[Propositions~3.6 and~3.7]{LZ2026}}] \label{prop: easy phi}
    Under notations above, assume that either
    \begin{itemize}
        \item $\phi: Y \to \GG$ is constant;
        \item $\phi$ is nonconstant and $\phi(Y) \not\subset \FF$; or
        \item $\phi$ is nonconstant, $\phi(Y) \subset \FF$, and $f(x)$ is a singular point of the plane curve $X \cap \phi(x)$ for each $x \in Y$.
    \end{itemize}
    Then there exists a real number $\varepsilon_X > 0$ depending only on $X$ such that
    \[
        2g(Y)-2 \ge \varepsilon_X \deg Y.
    \]
\end{proposition}

\begin{proof}
    If $\phi$ is constant, then $f(Y)$ itself is a plane curve in $X$.
    By Proposition~\ref{prop: plane section of X}, we have
    \[
        2g(Y)-2 \ge 4 \ge \frac{4}{5} \deg Y.
    \]

    Assume that $\phi(Y) \not\subset \FF$.
    Consider the incidence variety
    \[
        I_X \coloneqq \{ (x,\Lambda) \in X \times \GG \mid x \in \Lambda \}.
    \]
    Let $\pr_1:I_X \to X$, $\pr_2:I_X \to \GG$ be the projection maps and set $\widetilde{\phi} \coloneqq (f,\phi): Y \to I_X$.
    Since $X \cap \Lambda$ is finite for $\Lambda \in \GG \setminus \FF$ by Proposition~\ref{prop: plane section of X}, $\pr_1^{\ast}\Ocal_X(-1)$ is relatively generated over $\GG \setminus \FF$, i.e., the natural map $\pr_2^{\ast}(\pr_2)_{\ast}\pr_1^{\ast} \Ocal_X(-1) \to \pr_1^{\ast} \Ocal_X(-1)$ is surjective over $\GG \setminus \FF$.
    
    Choose an integer $a_X > 0$ such that $(\pr_2)_{\ast}\pr_1^{\ast}\Ocal_X(-1) \otimes \Ocal_{\GG}(a_X)$ is globally generated.
    Then $\pr_1^{\ast} \Ocal_X(-1) \otimes \pr_2^{\ast} \Ocal_{\GG}(a_X)$ is globally generated over $\GG \setminus \FF$.
    By the assumption, this implies that $\widetilde{\phi}^{\ast}(\pr_1^{\ast} \Ocal_X(-1) \otimes \pr_2^{\ast} \Ocal_{\GG}(a_X))$ is effective, so
    \[
        \deg Y \le a_X \deg_Y \phi^{\ast} \Ocal_{\GG}(1).
    \]
    Now by construction of $\phi$, we get
    \begin{equation} \label{eqn: degree of plucker}
        \deg_Y \phi^{\ast} \Ocal_{\GG}(1) \le \deg Y + \deg_Y N_{Y/X} = 2g(Y)-2,
    \end{equation}
    so we get
    \[
        2g(Y)-2 \ge a_X^{-1} \deg Y.
    \]

    Finally, assume that $\phi(Y) \subset \FF$ and $f(x)$ is singular in the plane curve $X \cap \phi(x)$ for each $x \in Y$.
    This happens precisely when $\mathbf{d} = (2,5)$.
    Consider another incidence variety
    \[
        I_X^{\mathrm{sing}} \coloneqq \{ (x,\Lambda) \in X \times \FF \mid x \in X \cap \Lambda \text{ is singular} \}.
    \]
    Then $I_X^{\mathrm{sing}}$ is finite over $\FF$, so the previous argument works as well.
\end{proof}

\subsection{Generic plane scroll} \label{subsec: generic plane scroll}

In this section, we further assume that
\begin{itemize}
    \item $\mathbf{d} = (2,5)$, i.e., $X$ is a very general hypersurface of degree five in $\QQ^4 \subset \PP^5$;
    \item there is a dominant map $f^{\ast}M_1 \to N_{Y/X}$;
    \item for the associated map $\phi:Y \to \GG(2,5)$, we have $\phi(Y) \subset \FF = F_2(\QQ^4)$; and
    \item $f(x)$ is a smooth point of the plane curve $X \cap \phi(x)$ for general $x \in Y$.
\end{itemize}
For the sake of completeness, we adapt the argument in \cite{LZ2026}.

Consider the incidence variety
\begin{equation} \label{eqn: incidence variety}
    \Ccal_{\FF} \coloneqq \{ (x,\Lambda) \in X \times \FF \mid x \in X \cap \Lambda \},
\end{equation}
then $\Ccal_{\FF} \to \FF$ is the universal family of plane curves in $X$ by Proposition~\ref{prop: plane section of X}.
Choose a stratification $\FF^{(i)}$ of $\FF$ such that the base change $\Ccal_{\FF}^{(i)} \coloneqq \Ccal_{\FF} \times_{\FF} \FF^{(i)} \to \FF^{(i)}$ admits a simultaneous normalization $\widetilde{\Ccal_{\FF}^{(i)}} \to \Ccal_{\FF}^{(i)} \to \FF^{(i)}$.
Then we obtain a morphism $\FF^{(i)} \to \overline{\Mcal}_{g_i}(X,\beta)$ to the moduli stack of Kontsevich stable maps to $X$, where $g_i$ is the geometric genus of plane curves parametrized by $\FF^{(i)}$ and $\beta \in H_2(X,\, \ZZ)$ is their classes.
After shrinking $\FF^{(i)}$ if necessary, there exists a smooth projective variety $\HH^{(i)}$ together with a generically finite map $\pi^{(i)}:\HH^{(i)} \to \overline{\FF^{(i)}}$ such that
\begin{itemize}
    \item $\pi^{(i)}$ is \'{e}tale over $\FF^{(i)}$;
    \item $\overline{\FF^{(i)}} \dashrightarrow \overline{\Mcal}_{g_i}(X,\beta)$ is resolved by a regular map $\HH^{(i)} \to \overline{\Mcal}_{g_i}(X,\beta)$.
\end{itemize}
Let $\Ccal^{\mathrm{univ}} \to \overline{\Mcal}_{g_i}(X,\beta)$ be the universal family of prestable curves, and $q^{(i)}:\Ccal_{\HH}^{(i)} \coloneqq \Ccal^{\mathrm{univ}} \times_{\overline{\Mcal}_{g_i}(X,\beta)} \HH^{(i)} \to \HH^{(i)}$ its pullback.
Then we have the following.

\begin{lemma} [{\cite[Lemma~4.3]{LZ2026}}] \label{lem: curve is stable}
    Every fiber of $q^{(i)}$ is Deligne--Mumford stable.
\end{lemma}

\begin{proof}
    By Proposition~\ref{prop: plane section of X}, every plane curve in $X$ is integral and has geometric genus at least three.
    By the flatness, the fiber $C_h \coloneqq (q^{(i)})^{-1}(h)$ over $h \in \HH^{(i)}$ is mapped onto the plane curve $X \cap \pi^{(i)}(h)$ under $\nu_h:C_h \to X$.
    Hence there is a unique component of $C_h$ that is mapped birationally onto $X \cap \pi^{(i)}(h)$ and every rational component of $C_h$ is contracted by $\nu_h$.
    Thus $C_h$ is Deligne--Mumford stable.
\end{proof}

Among the strata $\FF^{(i)}$, choose one containing the generic point of $\phi(Y)$.
Let $Y'$ be the normalization of a component of $Y \times_{\overline{\FF^{(i)}}} \HH^{(i)}$ that dominates $Y$.
Then we have the following diagram:
\[
\begin{tikzcd}
    \Sigma \arrow[r, "\text{min. res.}"] \arrow[rd] & [1.5em] \Sigma' \arrow[r] \arrow[d] & \Ccal_{\HH}^{(i)} \arrow[r] \arrow[rr, "\nu^{(i)}", bend left=20] \arrow[d, "q^{(i)}"'] & \Ccal^{\mathrm{univ}} \arrow[r] \arrow[d] & X \\
    & [1.5em] Y' \arrow[r] & \HH^{(i)} \arrow[r] & \overline{\Mcal}_{g_i}(X,\beta) &
\end{tikzcd}
\]
where $\Sigma \to \Sigma'$ is a minimal resolution.
Note that $\Sigma'$ has at worst $A_n$-singularities.
Since $f(x)$ is a smooth point of the plane curve $X \cap \phi(x)$ for general $x \in Y$, this induces a section $\sigma:Y' \to \Sigma$.

\begin{lemma} [{\cite[Lemma~4.5]{LZ2026}}] \label{lem: degree bound for generic plane}
    There exists an integer $b_i > 0$ depending only on $\HH^{(i)}$ such that
    \[
        r\deg Y \le 3(K_{\Sigma/Y'} \cdot \sigma(Y')) + b_i r \deg_Y \phi^{\ast} \Ocal_{\GG}(1),
    \]
    where $r \coloneqq \deg(Y' \to Y)$.
\end{lemma}

\begin{proof}
    Each fiber $C_h = (q^{(i)})^{-1}(h)$ over $h \in \HH^{(i)}$ is Deligne--Mumford stable by Lemma~\ref{lem: curve is stable}.
    Since $g_i \ge 3$, $\omega_{C_h}^{\otimes 3}$ is very ample and $H^1(C_h, \omega_{C_h}^{\otimes 3}) = 0$ by \cite[Theorem~1.2]{DM1969}.
    Hence the line bundle
    \[
        \omega_{\Ccal_{\HH}^{(i)}/\HH^{(i)}}^{\otimes 3} \otimes (\nu^{(i)})^{\ast}\Ocal_X(-1)
    \]
    is relatively generated over $\HH^{(i)}$.
    Choose an ample line bundle
    \[
        \Lcal^{(i)} \coloneqq (\pi^{(i)})^{\ast} \Ocal_{\overline{\FF^{(i)}}}(m_i) \otimes \Ocal_{\HH^{(i)}}(-E^{(i)})
    \]
    for some integer $m_i > 0$ and an exceptional divisor $E^{(i)} \subset \HH^{(i)}$, then
    \[
        \omega_{\Ccal_{\HH}^{(i)}/\HH^{(i)}}^{\otimes 3} \otimes (\nu^{(i)})^{\ast}\Ocal_X(-1) \otimes (q^{(i)})^{\ast}(\Lcal^{(i)})^{\otimes m_i'}
    \]
    is globally generated for some $m_i' > 0$.
    If we compute the intersection number of its pullback to $\Sigma$ with the section $\sigma(Y')$, since
    \begin{itemize}
        \item the image of $Y'$ in $\HH^{(i)}$ is not contained in the support of $E^{(i)}$; and
        \item the resolution $\Sigma \to \Sigma'$ is crepant,
    \end{itemize}
    we get the desired estimate with $b_i = m_im_i'$.
\end{proof}

\section{Proof of Theorem~\ref{thm: main theorem}} \label{sec: proof of main theorem}

By Remark~\ref{rmk: containment of line}, we only need to show that (\ref{thm: main 1}) implies Demailly hyperbolicity and Lang hyperbolicity.
When $m = 2$, clearly Demailly hyperbolicity implies Lang hyperbolicity; when $m \ge 3$, once we show that $d \ge 2m+c-1$ implies Demailly hyperbolicity, then
\begin{itemize}
    \item a curve in $X$ is of general type by Demailly hyperbolicity;
    \item a surface in $X$ is of general type by Proposition~\ref{prop: surface in Demailly}; and
    \item a subvariety of dimension at least three in $X$ is of general type by Theorem~\ref{thm: Ein result},
\end{itemize}
so $X$ is Lang hyperbolic.
Hence it suffices to show that (\ref{thm: main 1}) implies Demailly hyperbolicity.
In the remaining of the proof, we work over the setup in Section~\ref{sec: setup}.
Let $f:Y \to X$ be a generically injective map from a smooth complete curve.

If either $m = 2$ or $m \ge 3$ and $d > 2m+c-1$, then by \cite{DR2025} $X$ is Demailly hyperbolic.
Suppose now that $m \ge 3$ and $d = 2m+c-1$.
Assume that
\[
    \deg Y > d (2g(Y)-2),
\]
so by Lemma~\ref{lem: non Demailly hyperbolic}, we have either
\begin{itemize}
    \item $s_Y = m-1$ and $s_Y' = 0$; or
    \item $m = 3$ and $s_Y = s_Y' = 1$.
\end{itemize}
We assume the former one.
For general $x \in Y$, one can associate a canonical line $\ell_{x,\mathbf{F}} \subset \PP^n$ as in Lemma~\ref{lem: canonical line}(1).
Denote by $Q_s$ the image of the map
\[
    f^{\ast}M_1 \to \frac{N_{Y/X}}{\mu_{s-1}(f^{\ast}M_1^{\oplus (s-1)})}/\mathrm{tors}
\]
for each $1 \le s \le s_Y$.
Recall the diagram~(\ref{eqn: surface scroll}):
\[
\begin{tikzcd}
    & 0 \arrow[d] & 0 \arrow[d] & & \\
    & K_s \arrow[r, equal] \arrow[d] & K_s \arrow[d] & & \\
    0 \arrow[r] & f^{\ast}M_1 \arrow[r] \arrow[d] & S^1 \otimes \Ocal_Y \arrow[r] \arrow[d] & f^{\ast}\Ocal_X(1) \arrow[r] \arrow[d, equal] & 0 \\
    0 \arrow[r] & Q_s \arrow[r] \arrow[d] & \widetilde{Q}_s \arrow[r] \arrow[d] & f^{\ast}\Ocal_X(1) \arrow[r] & 0 \\
    & 0 & 0 & &
\end{tikzcd}
\]
Note that for general $x \in Y$, $L \cdot \mathbf{P}_s|_{\ell_{x,\mathbf{F}}} = 0$ for general $L \in S_{\ell_{x,\mathbf{F}}}^1$ and $\mathbf{P}_s \in S^{\mathbf{d-\mathbf{1}}}$, so $S_{\ell_{x,\mathbf{F}}}^1 \subseteq \ker[S_x^1 \to Q_s|_x]$.
Thus we have
\[
    \widetilde{Q}_s|_x = H^0(\ell_{x,\mathbf{F}},\, \Ocal(1)), \qquad
    Q_s|_x = H^0(\ell_{x,\mathbf{F}},\, \Ocal(1) \otimes \Ocal(-x)),
\]
and the map $S^1 \otimes \Ocal_Y \to \widetilde{Q}_s$ is given by $L \in S^1 \mapsto L|_{\ell_{x,\mathbf{F}}} \in \widetilde{Q}_s|_x$ for general $x \in Y$.
By Lemma~\ref{lem: canonical line}(2), there is an index $1 \le j \le c$ such that, up to the coordinate change,
\[
    \ell_{x,\mathbf{F}} = \{ X_2 = \dots = X_n = 0 \}
\]
and $F_j|_{\ell_{x,\mathbf{F}}}$ is a nonzero multiple of $X_1^{d_j}$.
Thus $F_j|_{\ell_{x,\mathbf{F}}}$ belongs to
\[
    Q_s^{d_j}|_x = H^0(\ell_{x,\mathbf{F}},\, \Ocal(d_j)(-d_j \cdot p))
\]
as an element in
\[
    \Symm^{d_j} \widetilde{Q}_s|_x = H^0(\ell_{x,\mathbf{F}},\, \Ocal(d_j)).
\]
Hence the image of $F_j \in S^{d_j}$ in $H^0(Y,\, \Symm^{d_j}\widetilde{Q}_s)$ belongs to $H^0(Y,\, Q_s^{d_j})$, which gives a rational section of $Q_s^{d_j}$.
Since $\Symm^{d_j} \widetilde{Q}_s/Q_s^{d_j}$ is torsion-free, the rational section is in fact regular, and it follows that $Q_s^{d_j}$ is effective.
In other words, $\deg_Y Q_s \ge 0$ for each $s$, so $\deg_Y N_{Y/X} \ge 0$ as well.
Therefore, we have
\[
    2g(Y)-2 \ge (d-n-1) \deg Y = (m-2) \deg Y.
\]
This proves Demailly hyperbolicity of $X$ when $m \ge 4$.

To complete the proof, we need to deal with the case where $m = 3$ and $s_Y = s_Y' = 1$.
Then there are only finitely many candidates for $\mathbf{d}$: $(6)$, $(2,5)$, $(3,4)$, $(2,2,4)$, $(2,3,3)$, $(2,2,2,3)$, and $(2,2,2,2,2)$.
The case of sextic threefolds is treated by \cite{LZ2026}, so we assume that $c \ge 2$.

Since there is a dominant map $f^{\ast}M_1 \to N_{Y/X}$, one can associate a map $\phi:Y \to \GG(2,n)$.
Let $X' \subset \PP^n$ be the complete intersection fourfold defined by $F_1, \dots, F_{c-1}$, and $\FF \subset \GG(2,n)$ the Fano scheme of planes on $X'$.
If one of the following holds:
\begin{itemize}
    \item $\phi$ is constant;
    \item $\phi$ is nonconstant and $\phi(Y) \not\subset \FF$; and
    \item $\phi$ is nonconstant, $\phi(Y) \subset \FF$, and $f(x)$ is a singular point of the plane curve $X \cap \phi(x)$ for every $x \in Y$,
\end{itemize}
then there is a real number $\varepsilon_X > 0$ depending only on $X$ such that
\[
    2g(Y)-2 \ge \varepsilon_X \deg Y
\]
by Proposition~\ref{prop: easy phi}.

Hence we may assume that $\mathbf{d} = (2,5)$, $\phi$ is nonconstant, and $f(x)$ is a smooth point of $X \cap \phi(x)$ for general $x \in Y$.
By Lemma~\ref{lem: degree bound for generic plane}, \cite[Corollary~4.4]{LZ2026}, and Equation~(\ref{eqn: degree of plucker}), there is an integer $b_i > 0$ depending only on $\HH^{(i)}$ such that
\[
    r \deg Y \le r(33m_i k_i + 33 + b_i)(2g(Y)-2)
\]
since $g_i \le 6$.
Here, $m_i$ is the integer appearing in the proof of Lemma~\ref{lem: degree bound for generic plane}, and $k_i$ is the degree of $\HH^{(i)} \to \overline{\FF^{(i)}}$.
These constants therefore depend only on $\HH^{(i)}$.
Since there are only finitely many strata, the constant is uniform in $f:Y \to X$.
This completes the proof of Theorem~\ref{thm: main theorem}.

\end{document}